\documentclass[11pt,a4paper]{article}
\usepackage{epsf,algorithm,epsfig,amsfonts,amsgen,amsmath,amstext,amsbsy,amsopn,amsthm,lineno}
\usepackage{color}
\usepackage{tikz}
\usepackage{cite}
\usepackage{enumerate}
\usepackage{float}
\usepackage{epstopdf}
\usepackage{subcaption}
\usepackage{multicol}
\usepackage{amssymb}
\usetikzlibrary{decorations.pathreplacing,calligraphy}
\usetikzlibrary{calc}

\definecolor{revision}{RGB}{184,0,0}
\newcommand{\rev}[1]{\textcolor{revision}{#1}}
\newtheorem{theorem}{Theorem}[section]
\newtheorem{lemma}[theorem]{Lemma}
\newtheorem{proposition}[theorem]{Proposition}
\newtheorem{corollary}[theorem]{Corollary}
\newtheorem{problem}[theorem]{Problem}
\newtheorem{conjecture}[theorem]{Conjecture}
\newtheorem{construction}[theorem]{Construction}
\newtheorem{claim}{Claim}

\numberwithin{equation}{section}
\begin{document}

\title{\bf\Large On the structure and size of extremal graphs with a given number of perfect matchings \thanks{This research was supported by National Key Research and Development Program of China (No.~2023YFA1010203), National Natural Science Foundation of China (Nos.~12271235, 12401464, and 12471334), Fujian Key Laboratory of Granular Computing and Applications (Minnan Normal University), Natural Science Foundation of Fujian Province (No. 2026J002034) and Institute of Meteorological Big Data-Digital Fujian.}
}
\date{}
\author{Fuliang Lu$^{a}$, Zixuan Yang$^{b}$\thanks{Corresponding author.}
~\\[2mm]
\small $^{a}$School of Mathematics and Statistics,\\
\small Minnan Normal University, Zhangzhou, Fujian, P.R. China\\
\small $^{b}$School of Mathematics, \\
\small Northwest University, Xi'an, Shaanxi, P.R. China\\}
\maketitle

\begin{abstract}
For a graph $G$, let $n(G)$, $e(G)$, and $\Phi(G)$ denote the number of vertices, the number of edges, and the number of perfect matchings, respectively. Let $c(G)=e(G)-n(G)^2/4$ and
let $f(n, p)$ denote the maximum number of edges in a graph
having $n$ vertices and exactly $p$ perfect matchings. Let $c_p=f(n,p)-n^2/4$.

Hartke, Stolee, West, and Yancey conjectured that,  for $p\in\mathbb N$, if integers $k$ and $t$ satisfy
$k(2t-1)!!\le p<(k+1)(2t-1)!!$ with  $1\le k\le2t$, then $c_p\le C_p$,
where $C_p=t(t-1)+k-1$.
Based on Lov\'asz's Cathedral Theorem and the Kelmans transformation,
we show that if $G$ is matchable and $c(G)\ge0$, then $\Phi(G)\ge L(c(G))$, where  $L\bigl(C_p
\bigr)=k(2t-1)!!$. Therefore, we present a proof of the conjecture of Hartke et al., and answer two  problems of Dudek and Schmitt. Moreover,  Hartke et al. conjectured  that  $\displaystyle\lim_{p\to\infty}m_p=\infty$, where $m_p=\min\{c_q:q\ge p\}$. We also present a proof of this conjecture.

\medskip

\end{abstract}


\setcounter{footnote}{0}
\renewcommand{\thefootnote}{}
\footnotetext{E-mail addresses:  {\tt flianglu@163.com (F. Lu), yangzixuan@nwpu.edu.cn (Z. Yang)}}


\section{Introduction}\label{sec:intro}

All graphs are finite, simple, and undirected. 
Let $\Phi(G)$ denote the number of perfect matchings in $G$. 
We call a graph \emph{matchable} if $\Phi(G)>0$ (we let $\Phi(\emptyset)=1$).
Let $n\ge2$ be even and let $p\ge1$ be an integer.
If   there exists  some $n$-vertex graph has exactly $p$ perfect matchings, we call $n$ \emph{admissible for $p$} and let
\[
 f(n,p)=\max\{e(G):n(G)=n,\ \Phi(G)=p\}.
\]
An $n$-vertex graph containing exactly $p$ perfect matchings and $f(n,p)$ edges is \emph{$p$-extremal}.

For a graph $G$ on $n$ vertices and $m$ edges, one can verify whether a perfect matching exists in $O(n^{1/2}m)$ time \cite{MiVa1980}. By contrast, counting perfect matchings is a \#P-complete problem, even restricted to bipartite graphs \cite{Va1979}. Several bounds for $\Phi(G)$ have been established based on the vertex-degree sequence of $G$. 
For a  bipartite $G$ with equal parts of size $n$, and let $d_1,\dots,d_n$ denote the degrees of vertices in one partition. Brègman’s theorem \cite{Br1973} states that 
$
\Phi(G) \le \prod_{i=1}^n (d_i!)^{1/d_i}.
$
Kahn and Lovász (unpublished) obtained an analogous bound for general graphs; alternative proofs were subsequently provided  by Alon and Friedland \cite{AlFr2008}. For an arbitrary graph $G$ with vertex degrees $d_1,\dots,d_n$, the Kahn–Lovász theorem states
$
\Phi(G) \le \prod_{i=1}^n (d_i!)^{1/2d_i}.
$
Entropy-based arguments were later used to rederive both inequalities: Radhakrishnan \cite{Ra1997} gave such a proof for Brègman’s theorem,   Cutler and Radcliffe \cite{CuRa2011} did the same for the Kahn–Lovász theorem, and Cuckler and  Kahn \cite{CuKa2009} obtained a entropy bound for perfect matchings. Gross, Kahl, and Saccoman \cite{GrKaSa2010} investigated $\Phi(G)$ over graphs with a prescribed number of edges, identifying the extremal graphs that attain the minimum and maximum values of $\Phi(G)$.

There are some upper bounds for the size of a graph with a given number of perfect matchings.
Hetyei (see Corollary~5.3.14 in \cite{lp}) proved that $f(n,1)=n^2/4$ for all positive even $n$. Also in \cite{WaShYu2015}, these kind of graphs are investigated by Wang, Shang, and Yuan.
The \emph{excess} of $G$, denoted by $c(G)$, is equal to $e(G)-n(G)^2/4.$

\begin{theorem}[Dudek and Schmitt, {\cite{ds}}]\label{thm:stabilization}
For $p\in\mathbb N$, there is an integer $c_p$ and a threshold $n_p$
such that $f(n,p)=n^2/4+c_p$ when $n\ge n_p$ and $n$ is even.
Also, $-(p-1)(p-2)\le c_p\le p$.
\end{theorem}

Dudek and Schmitt \cite{ds} also asked whether the excess
$f(n,p)-n^2/4$ is sublinear in the number of perfect matchings.

\begin{problem}[Dudek and Schmitt, {\cite{ds}}]\label{prob:sublinear}
Is it true that $f(n,p)=n^2/4+o(p)$ as $p\to\infty$, uniformly over orders $n$ admissible for $p$?
\end{problem}

Dudek and Schmitt \cite{ds} determined $c_p$ and $n_p$ for $1\le p\le6$.
Later, Hartke, Stolee, West, and Yancey \cite{hswy} developed a structural approach based on Lov\'asz's Cathedral Theorem and extended  $c_p$ and $n_p$ to $p\le10$.
Hartke et. al also  proved  that $c_p>0$ for $p\ge2$, as conjectured by Dudek and Schmitt \cite{ds}.
For graphs of fixed order and size, Keough and Radcliffe \cite{kr} determined the minimum number of matchings of each prescribed size.
In the following, we require the graphs to be matchable.

\begin{construction}[Hetyei extension]\label{con:extension}
Let $G^+$ be obtained from $G$ by adding a vertex $x$ adjacent to
every vertex of $G$ and a vertex $y$ adjacent only to $x$.
\end{construction}

For $t\ge1$, let $D_t=(2t-1)!!=\Phi(K_{2t})$.
Given $p\ge1$, let $t$ be the unique integer with $D_t\le p<D_{t+1}$ and let $k=\lfloor p/D_t\rfloor$.
Since $D_{t+1}=(2t+1)D_t$, we have $1\le k\le2t$.
Hartke et al. \cite{hswy} proposed the following upper bound.

\begin{conjecture}[Hartke et al., \cite{hswy}]\label{conj:upper}
For $p\in\mathbb N$, if integers $k$ and $t$ are defined uniquely by
$kD_t\le p<(k+1)D_t$ with  $1\le k\le2t$, then $c_p\le C_p$,
where $C_p=t(t-1)+k-1$.
\end{conjecture}

One can see that the intervals $[t(t-1),t(t+1)-1]$ for $t\ge1$ partition the nonnegative integers. Thus each integer $c\ge0$ has a unique representation \rev{$c$}$=t(t-1)+k-1$ with $1\le k\le2t$.

Since the complete graph on \(2t\) vertices contains \((2t-1)!!\) perfect matchings, we have $f(n, (2t-1)!!) \ge  n^2/4 + t^2 - t$ for all even \(n \ge 2t\), which is tight  for \(t = 1\) and \(t = 2\).
Dudek and Schmitt \cite{ds} posed the problem that whether this bound is also tight for any $t$.

\begin{problem}[Dudek and Schmitt, \cite{ds}]\label{pro2}
Determine whether  $f(n, (2t-1)!!) =  n^2/4 + t^2 - t$ holds for all sufficiently large even \(n\).
\end{problem}

Let $L$ be the function defined by
\begin{equation}\label{eq:L}
 L\bigl(t(t-1)+k-1\bigr)=kD_t.
\end{equation}

\begin{theorem}\label{thm:upper}
If $G$ is matchable and $c(G)\ge0$, then $\Phi(G)\ge L(c(G))$.
\end{theorem}

\noindent\textbf{Remark.}
The bound in Theorem \ref{thm:upper} is sharp, which follows immediately from the Star-Removal Lemma obtained by Hartke et al. (see Lemma 8.1 in  \cite{hswy}).
For \( t \ge 1 \) and \( 1 \le k \le 2t \), remove \( 2t+1-k \) edges incident to a fixed vertex from the complete graph \( K_{2t+2} \).
The resulting graph contains exactly \( kD_t = L\bigl(t(t-1)+k-1\bigr) \) perfect matchings, with excess exactly \( t(t-1)+k-1 \).
Thus every nonnegative integer excess \( c \) is achievable with \( \Phi(G) = L(c) \).

As the first corollary of Theorem \ref{thm:upper}, we show that Conjecture \ref{conj:upper} is true.

\begin{corollary}\label{cor:upper}
For every positive integer $p$, we have $c_p\le C_p$.
Consequently, $f(n,p)\le n^2/4+C_p$ for every order $n$ admissible
for $p$.
\end{corollary}

As the second corollary of Theorem \ref{thm:upper}, we give an answer for Problem \ref{pro2}.

\begin{corollary}\label{cor:envelope}
For $t\ge1$ and even $n$, $f(n,D_t)=n^2/4+t(t-1)$ if $n\ge2t$,
and $f(n,kD_t)=n^2/4+t(t-1)+k-1$ if $2\le k\le2t$ and $n\ge2t+2$.
Moreover, $\max_{1\le q\le p}c_q=C_p$ for every positive integer $p$.
\end{corollary}

As another direct consequence of Theorem 1.5 combined with our lower bound construction in Section 4, we give a complete affirmative answer to Problem \ref{prob:sublinear}.

\begin{corollary}\label{cor:sublinear}
For all admissible even orders \(n\), we have $f(n,p) =  n^2/4 + O\bigl((\log p)^2\bigr)$ uniformly in \(p\).
In particular, \(f(n,p) = n^2/4 + o(p)\) as \(p\to\infty\).
\end{corollary}

Our  second result in this paper concerns the growth of $c_p$ over all large matching counts. Let $m_p=\min\{c_q:q\ge p\}$.
The minimum exists since $c_1=0$ by Hetyei's theorem, $c_q>0$ for $q\ge2$ by \cite[Theorem~2.3]{hswy}, and every $c_q$ is an integer.
Hartke et al. \cite{hswy} conjectured that $m_p\to\infty$, and asked about a logarithmic
or larger uniform lower bound.

\begin{conjecture}[Hartke et al., \cite{hswy}]\label{conj:lower}
$\displaystyle\lim_{p\to\infty}m_p=\infty$.
\end{conjecture}

We obtain a logarithmic lower bound and an explicit order from which the bound holds, which proves Conjecture \ref{conj:lower}.

\begin{theorem}\label{thm:lower}
For every integer $p\ge2$, we have $m_p\ge (\log_3 p)/3$.
\end{theorem}

\section{Preliminaries}\label{sec:prelim}

An edge of a matchable graph $G$ is \emph{extendable} if the edge belongs to a perfect
matching of $G$, and \emph{free} otherwise. The \emph{extendable subgraph} of $G$ is the
spanning subgraph whose edges are the extendable edges of $G$. A \emph{chamber} of $G$ is
the subgraph of $G$ induced by the vertex set of a component of the extendable subgraph.

Every vertex of a matchable graph $G$ is incident to an extendable edge, so
the vertex sets of the  chambers of $G$ partition $V(G)$. Perfect matchings in $G$ are
formed by independently choosing perfect matchings in   each chamber of $G$.
Hence, when $G$  is matchable,  an edge of a chamber of $G$ is extendable in the chamber if and only if the edge is extendable in $G$.

\begin{lemma}[Hartke et al., Lemma~3.2 in \cite{hswy}]\label{lem:product}
If a matchable graph $G$ has chambers $H_1,\ldots,H_k$, then
$\Phi(G)=\prod_{i=1}^k\Phi(H_i)$.
\end{lemma}

We next show that the sum of the chamber excesses is an upper bound
on $c(G)$.

\begin{lemma}\label{lem:cross}
Let $H_1,\ldots,H_m$ be the chambers of a nonempty matchable graph $G$.
Then $c(G)\le\sum_{i=1}^m c(H_i)$.
\end{lemma}

\begin{proof}
Let $n_i=|V(H_i)|$, where $1\le i\le m$, and let $M$ be a perfect matching of $G$.
For $1\le i<j\le m$, let $ab,uv\in M$ with $ab\in E(H_i)$ and $uv\in E(H_j)$.
We assert that  at most two edges join  $\{a,b\}$ to $\{u,v\}$.
Indeed, otherwise, if at least three edges join $\{a,b\}$ to $\{u,v\}$, then two of those edges are disjoint and can replace $ab$ and $uv$ in $M$.
By such a replacement, we get an extendable edge between two different chambers, which contradicts the definition of a chamber.
Since each edge between $H_i$ and $H_j$ is counted for exactly one pair of matching edges, there are at most $2(n_i/2)(n_j/2)=n_i n_j/2$ edges between the two chambers, where $1\le i<j\le m$.
Thus, we have $e(G)\le\sum_{1\le i\le m} e(H_i)+\tfrac12\sum_{1\le i<j\le m}n_i n_j$.
Subtracting $(\sum_{1\le i\le m} n_i)^2/4$ gives $c(G)\le\sum_{1\le i\le m} c(H_i)$.
\end{proof}

Now we introduce the Lov\'asz's Cathedral Theorem.
A matchable graph is \emph{elementary} if the extendable subgraph is connected, and \emph{saturated} if adding any missing edge increases the number of perfect matchings.
Let $o(D)$ denote the number of odd components of a graph $D$. A \emph{barrier} of a matchable graph $G$ is a set $B\subseteq V(G)$ with $o(G-B)=|B|$.

\begin{lemma}[Lov\'asz and Plummer, {\cite[Lemma~5.2.1]{lp}}]\label{lem:barriers}
If $G$ is elementary, then the family of maximal barriers in $G$ is a partition
of $V(G)$, denoted $\mathcal P(G)$.
\end{lemma}

An edge is free if and only if both ends belong to the same maximal barrier
\cite[Lemma~5.2.2(b)]{lp}. 
In a saturated elementary graph, each maximal barrier induces a clique.

\begin{construction}[The Cathedral Construction]\label{con:cathedral}
A graph $G$ is a \emph{cathedral} if it consists of (1) a saturated elementary graph
$G_0$, (2) disjoint cathedrals $G_1,\ldots,G_t$ corresponding to the maximal barriers
$X_1,\ldots,X_t$ of $G_0$, and (3) edges joining every vertex of $X_i$ to every
vertex of $G_i$, for $1\le i\le t$. The graph $G_0$ is the \emph{foundation} of
the cathedral. The cathedral $G_i$ may have no vertices when $i>0$. Thus every
saturated elementary graph is a cathedral (with empty cathedrals over its barriers).
\end{construction}

Since the cathedral construction has a cathedral  over  each maximal barrier of
$G_0$, the construction is recursive, built from saturated elementary graphs. Each
nonempty subcathedral $G_i$ contains a saturated elementary graph $G_{i,0}$, and
each maximal barrier $X_{i,j}\in\mathcal P(G_{i,0})$ has a cathedral $G_{i,j}$
over  $X_{i,j}$  in $G_i$.

\begin{theorem}[The Cathedral Theorem, {\cite[Theorem~5.3.8]{lp}}]\label{thm:cathedral}
A nonempty matchable  graph $G$ is saturated if and only if it is a cathedral.
The foundation $G_0$ in the cathedral construction of $G$ is unique, and every
perfect matching in $G$ contains a perfect matching of $G_0$.
\end{theorem}

Since each perfect matching in a cathedral $G$ contains a perfect matching of $G_0$,
the edges joining $G_0$ to the cathedrals $G_1,\ldots,G_t$ appear in no perfect
matching. Therefore, $G_0$ is a chamber in $G$. Recursively, the foundations of
the subcathedrals are the chambers of $G$.

Next we introduce  the  Kelmans transformation.
For a vertex $x$ of $G$, let $N_G(x)$ and $d_G(x)$ denote the neighborhood and
degree of $x$, respectively. For distinct vertices $x,y$, we say that $x$
\emph{dominates} $y$ if $N_G(y)\setminus\{x\}\subseteq N_G(x)\setminus\{y\}$.
The vertices $x,y$ are \emph{comparable} if one dominates the other. A graph is
\emph{threshold} if every pair of vertices is comparable.

Note that if $x,y$ are comparable and $d_G(x)\ge d_G(y)$, then $x$ dominates $y$.
Indeed, the neighborhoods with the other vertex removed are nested, and the
neighborhood of $x$ has at least as many remaining vertices as the neighborhood of
$y$. Restricting both neighborhoods to an induced subgraph preserves the inclusion,
so domination holds in every induced subgraph containing the pair.

Let $x,y$ be distinct vertices of $G$.
The \emph{Kelmans transformation} $S_{x,y}(G)$ replaces $yw$ with $xw$ for every $w\in N_G(y)\setminus(N_G(x)\cup\{x\})$.
One can see that  the Kelmans transformation retains the number of edges. Csikv\'ari \cite[Theorem~3.2]{csikvari} proved that
\begin{equation}\label{eq:kelmans}
 \Phi(S_{x,y}(G))\le\Phi(G).
\end{equation}

Finally, we give some properties  of  the function $L$ defined by \eqref{eq:L}.
Note that consecutive values on the interval with index $t$ differ by $D_t$, and
that the first value on the next interval is $D_{t+1}=(2t+1)D_t>2tD_t$.
Thus $L$ is strictly increasing and $L(0)=1$.

\begin{proposition}\label{prop:increment}
Let $t,x,h$ be integers with $t\ge1$, $x\ge t(t-1)$, and $0\le h\le2t$.
Then $L(x+h)\le(h+1)L(x)$.
\end{proposition}

\begin{proof}
Let $x=r(r-1)+q-1$ with $1\le q\le2r$. Since $x\ge t(t-1)$, we have
 $r\ge t$ and hence $h\le2r$. If $q+h\le2r$, then by \eqref{eq:L}, we have
\[
 L(x+h)=(q+h)D_r\le(h+1)qD_r=(h+1)L(x).
\]
Suppose that $q+h>2r$. Note that $1\le q+h-2r\le2r$. So
$x+h=r(r+1)+(q+h-2r)-1$ belongs to the interval with index $r+1$.
By \eqref{eq:L} and $D_{r+1}=(2r+1)D_r$, we have
\[
 \frac{(h+1)L(x)-L(x+h)}{D_r}
 =(h+1)q-(q+h-2r)(2r+1)=(2r-h)(2r+1-q)\ge0,
\]
which proves the result.
\end{proof}

\begin{proposition}\label{prop:submult}
For integers $a,b\ge0$, we have $L(a+b)\le L(a)L(b)$.
\end{proposition}

\begin{proof}
By symmetry, we may assume $a\ge b$. Let $b=s(s-1)+\ell-1$ with $1\le\ell\le2s$.
To pass from $a$ to $a+b$, first add $\ell-1$ and then add $2j-2$ for
$j=1,\ldots,s$. Note that every increment is at most $2s$ and every starting
value is at least $a\ge b\ge s(s-1)$. Thus by repeated applications of
Proposition~\ref{prop:increment}, we have
\[
 L(a+b)\le L(a)\,\ell\prod_{j=1}^s(2j-1)=L(a)L(b).\qedhere
\]
\end{proof}

\section{Proof of Theorem~\ref{thm:upper}}\label{sec:upper-proof}

In the section, we prove Theorem~\ref{thm:upper}.
The outline of the proof as follows.
Let $F$ be a nonempty matchable graph with $c(F)\ge0$.
To prove $\Phi(F)\ge L(c(F))$, we first maximize the number of edges among graphs on $V(F)$ such that the number of  perfect matchings is between 1 and $\Phi(F)$.
Among the maximizers, let $G$ have the largest sum of squared degrees.
The Kelmans transformation and the Cathedral Theorem show that every chamber of $G$ is threshold (i.e., Lemma~\ref{lem:reduction}).
In each chamber $H$, deleting a minimum-degree vertex and one of its neighbors gives recurrences for $c(H)$ and $\Phi(H)$ (i.e., Lemma~\ref{lem:peel}).
We use the recurrences to prove $\Phi(H)\ge L(c(H))$ (i.e., Lemma~\ref{lem:threshold}).
Since the chamber matching counts multiply, the chamber excesses sum to at least $c(G)$,
and $L(a+b)\le L(a)L(b)$ by Proposition \ref{prop:submult}, we obtain $\Phi(F)\ge L(c(F))$.

\begin{lemma}\label{lem:reduction}
Let $F$ be a nonempty matchable graph. Then there is a saturated graph
$G$ on $V(F)$ with $e(G)\ge e(F)$ and $1\le\Phi(G)\le\Phi(F)$ such that
every chamber of $G$ is threshold.
\end{lemma}

\begin{proof}
Let $P=\Phi(F)$ and let $\mathcal G$ be the family of graphs $J$ on $V(F)$ with $1\le\Phi(J)\le P$. For $J\in\mathcal G$, let $Q(J)=\sum_{v\in V(J)}(d_J(v))^2$.
Let $G\in\mathcal G$ maximize $e(G)$ and, among graphs with the maximum number of edges, maximize $Q(G)$.
Since $F\in\mathcal G$, we have $e(G)\ge e(F)$.
Note that adding a missing edge without increasing $\Phi(G)$ would give a graph in $\mathcal G$ with more edges.
So $G$ is saturated.

\begin{claim}\label{cl:shift}
Let $x,y\in V(G)$.
If $xy$ is extendable or if $x,y$ have a common neighbor $z$ such that $yz$ is extendable, then $x,y$ are comparable.
\end{claim}

\begin{proof}[Proof of Claim~\ref{cl:shift}]
Suppose, for a contradiction, that $x,y$ are not comparable and let $G'=S_{x,y}(G)$.
Let $M$ be a perfect matching containing $xy$ or $yz$, as guaranteed by the hypothesis.
The transformation retains $xy$ and retains $yz$ when $z$ is a common neighbor.
Since the transformation deletes only edges incident with $y$, every edge of $M$ remains in $G'$.
By \eqref{eq:kelmans}, we have $1\le\Phi(G')\le\Phi(G)\le P$, which implies that $G'\in\mathcal G$.

Let $a=|N_G(y)\setminus(N_G(x)\cup\{x\})|$ and $b=|N_G(x)\setminus(N_G(y)\cup\{y\})|$. Since $x,y$ are not comparable, we have $a,b>0$.
The degrees of $x,y$ change by $a,-a$, respectively, and every other vertex retains the same degree.
As $d_G(y)-d_G(x)=a-b$, we have
\[
 Q(G')-Q(G)=2a\bigl(d_G(x)-d_G(y)+a\bigr)=2ab>0.
\]
Since $e(G')=e(G)$, the inequality $Q(G')>Q(G)$ contradicts the choice of $G$.
Hence the claim holds.
\end{proof}

Let $H$ be a chamber of $G$, and let $u$ be a vertex of $V(H)$  with maximum degree in $G$.

\begin{claim}\label{cl:dom}
The vertex $u$ is adjacent to and dominates every vertex of $V(H)\setminus\{u\}$ in $G$.
\end{claim}

\begin{proof}[Proof of Claim~\ref{cl:dom}]
Let $v\in V(H)\setminus\{u\}$.
Since $u,v$ belong to the same chamber, there is a simple path $u=x_0,x_1,\ldots,x_h=v$ consisting of extendable edges.
We show by induction on $i$ that $u$ is adjacent to and dominates $x_i$ for $1\le i\le h$.
Since $ux_1$ is extendable, by Claim~\ref{cl:shift} and the maximality of $d_G(u)$, we obtain that $u$ dominates $x_1$.

Let $1\le i<h$ and suppose $u$ is adjacent to and dominates $x_i$.
Since $x_ix_{i+1}\in E(G)$, domination implies that $ux_{i+1}\in E(G)$.
Note that $x_i$ is now a common neighbor of $u,x_{i+1}$ and that $x_ix_{i+1}$ is extendable.
So by Claim~\ref{cl:shift}, $u$ and $x_{i+1}$ are comparable.
As $d_G(u)\ge d_G(x_{i+1})$, the vertex $u$ dominates $x_{i+1}$, which completes the induction.
\end{proof}

By Theorem~\ref{thm:cathedral}, $H$ is saturated and elementary.
Let $B$ denote the unique maximal barrier of $H$ containing $u$.

\begin{claim}\label{cl:outside}
For any vertex $r \in V(H) \setminus B$, $r$ is comparable with every other vertex of $H$.
\end{claim}

\begin{proof}[Proof of Claim~\ref{cl:outside}]
Let $r\in V(H)\setminus B$.
By Claim~\ref{cl:dom}, we have $ur\in E(H)$.
Since $u$ and $r$ belong to distinct maximal barriers,  the characterization of free edges following Lemma~\ref{lem:barriers} shows that $ur$ is extendable in $H$.
By the chamber decomposition in Lemma~\ref{lem:product}, $ur$ is also extendable in $G$. Thus by Claim~\ref{cl:shift}, we obatin that $u$ and $r$ are comparable in $G$.

Let $w\in V(H)\setminus\{u,r\}$.
Note that $u$ is a common neighbor of $w,r$ and that $ru$ is extendable.
So Claim~\ref{cl:shift} implies that $w$ and $r$ are comparable in $G$.
In both cases, comparability in $G$ implies comparability in $H$ since $H$ is an induced subgraph.
Hence the claim holds.
\end{proof}

By Claim~\ref{cl:outside}, it is suffice to show that any two vertices in $B$ are comparable in $H$.
Suppose, by contradiction, that $b_1,b_2\in B$ are not comparable in $H$.
Then there are vertices $r,s\in V(H)\setminus\{b_1,b_2\}$ such that $b_1r,b_2s\in E(H)$ and
$b_1s,b_2r\notin E(H)$.
Since $B$ induces a clique, both $r$ and $s$ lie outside $B$.
The edges from $b_1,b_2$ to $r,s$ show that $r,s$ are not comparable in $H$, which contradicts Claim~\ref{cl:outside}.
Thus every pair  of  vertices in $H$ is comparable, so $H$ is threshold.
Since $H$ is arbitrary, the lemma follows.
\end{proof}

\begin{lemma}\label{lem:peel}
Let $T$ be a matchable threshold graph. Let $x$ be a vertex of $T$
with minimum degree $d$, and let $u\in N_T(x)$. Then $u$ is universal,
$T'=T-\{x,u\}$ is matchable and threshold, $\Phi(T)=d\,\Phi(T')$, and
\begin{equation}\label{eq:peeling}
 c(T)=c(T')+d-1.
\end{equation}
In particular, $c(T)\ge0$.
\end{lemma}

\begin{proof}
We first prove that $u$ is universal.
Let $z$ be any vertex of $V(T)\setminus\{x,u\}$.
Since $x$ has minimum degree, $|N_T(x)\setminus\{z\}|\le|N_T(z)\setminus\{x\}|$.
The threshold property implies that the two neighborhoods are nested.
Thus $u\in N_T(x)\setminus\{z\}\subseteq N_T(z)\setminus\{x\}$, which implies that $uz\in E(T)$.
By the arbitrarity of $z$, $u$ is universal.

For each $v\in N_T(x)$, by deleting $xv$, we get a bijection from the perfect matchings of $T$ containing $xv$ to the perfect matchings of $T-\{x,v\}$.
Note that every neighbor of $x$ is universal.
So for $v\ne u$, interchanging $u$ and $v$ and fixing all other vertices   gives an automorphism of $T$.
Thus $T-\{x,v\}\cong T-\{x,u\}=T'$ for every $v\in N_T(x)$.
Partitioning the perfect matchings of $T$ by the partner of $x$, we have
\[
 \Phi(T)=\sum_{v\in N_T(x)}\Phi(T-\{x,v\})=d\,\Phi(T').
\]
Since $T$ is matchable, $\Phi(T)>0$, which implies that $\Phi(T')>0$.
Hence $T'$ is matchable.

Now we show that $T'$ is threshold.
Let  $a,b$ be distinct vertices of $T'$.
Since $T$ is threshold, we may assume that $N_T(a)\setminus\{b\}\subseteq N_T(b)\setminus\{a\}$.
As $T'$ is induced by $V(T)\setminus\{x,u\}$, intersecting both sides with $V(T')$ gives $N_{T'}(a)\setminus\{b\}\subseteq N_{T'}(b)\setminus\{a\}$.
Thus every pair of vertices of $T'$ is comparable, which implies that $T'$ is threshold.

Finally, we discuss the value of $c(T)$. Let $n=|V(T)|$.
Deleting $x$ and $u$ removes $d+(n-1)-1=n+d-2$ edges, while $n^2/4-(n-2)^2/4=n-1$.
Thus $c(T)-c(T')=d-1$.
At each subsequent deletion, the remaining graph is matchable and threshold, so its minimum
degree is at least one whenever the graph is nonempty.
Iterating the identity in \eqref{eq:peeling} to the empty graph, we have $c(T)\ge0$.
This completes the proof of Lemma \ref{lem:peel}.
\end{proof}

\begin{lemma}\label{lem:threshold}
If $T$ is a matchable threshold graph, then $\Phi(T)\ge L(c(T))$.
\end{lemma}

\begin{proof}
We proceed by induction on $|V(T)|$.
If $T$ is empty, then $\Phi(T)=1=L(c(T))$.
So we assume that $T$ is nonempty.
Let $x$ be a vertex with minimum degree $d$, let $u$ be a neighbor of $x$, and let $T'=T-\{x,u\}$.
If $d=1$, then by Lemma~\ref{lem:peel}, we have $\Phi(T)=\Phi(T')$ and $c(T)=c(T')$, so the induction hypothesis proves the bound.

For $d\ge2$, let $r=\lfloor d/2\rfloor$. We show that $c(T')$ is
large enough to apply Proposition~\ref{prop:increment} with increment $d-1$.

\begin{claim}\label{cl:residual}
$c(T')\ge r(r-1)$.
\end{claim}

\begin{proof}[Proof of Claim \ref{cl:residual}]
Note that $n(T)$ is even and $n(T)\ge d+1\ge2r+1$.
So we have $n(T)\ge2r+2$, which implies that  $n(T')\ge2r$.
To bound $\delta(T')$, let $v\in V(T')$.
If $v$ is adjacent to $x$ in $T$, then $v$ is universal in $T$ by Lemma~\ref{lem:peel}, so $d_{T'}(v)=n(T)-3\ge2r-1$.
If $v$ is nonadjacent to $x$, then $v$ loses only $u$, so $d_{T'}(v)\ge d-1\ge2r-1$.
Thus $\delta(T')\ge2r-1$.

Starting with $T'$, apply the deletion of Lemma~\ref{lem:peel} $r$ times.
At the start of step $j+1$, the minimum degree is at least $2r-1-2j$, since each deletion removes at most two neighbors of any remaining vertex.
The final graph has nonnegative excess by Lemma~\ref{lem:peel} if nonempty and excess zero otherwise.
Summing the excess differences in \eqref{eq:peeling}, we have
\[
 c(T')\ge\sum_{j=0}^{r-1}(2r-2-2j)=r(r-1).
\]
Hence the claim holds.
\end{proof}

Since $d-1\le2r$, by Claim~\ref{cl:residual} and
Proposition~\ref{prop:increment}, we have $L(c(T')+d-1)\le dL(c(T'))$.
By Lemma~\ref{lem:peel} and the induction hypothesis,  we obtain
\[
 L(c(T))=L(c(T')+d-1)\le dL(c(T'))\le d\,\Phi(T')=\Phi(T).
\]
This completes the proof of Lemma \ref{lem:threshold}.
\end{proof}

We now show that $c_p$ is the maximum excess among all graphs with exactly $p$ perfect matchings.
Note that every perfect matching of $G^+$ contains $xy$.
So deleting $xy$ gives a bijection with the perfect matchings of $G$.
Since $n(G^+)=n(G)+2$ and $e(G^+)=e(G)+n(G)+1$, we have
\begin{equation}\label{eq:extension}
 \Phi(G^+)=\Phi(G)\qquad\text{and}\qquad c(G^+)=c(G).
\end{equation}
Let $G$ contain exactly $p$ perfect matchings.
By repeated Hetyei extensions and \eqref{eq:extension}, some graph of order at least $n_p$ contain $p$ perfect matchings and excess $c(G)$, which implies that $c(G)\le c_p$.
A $p$-extremal graph of any even order at least $n_p$ attains $c_p$.
Thus
\begin{equation}\label{eq:attainment}
 c_p=\max\{c(G):\Phi(G)=p\}.
\end{equation}

\begin{proof}[Proof of Theorem~\ref{thm:upper}]
Let $G$ be matchable with $c(G)\ge0$. If $G$ is empty, then $\Phi(G)=1=L(0)$.
Otherwise, by Lemma~\ref{lem:reduction}, there is a graph $F$ of the same order with $c(F)\ge c(G)$, $\Phi(F)\le\Phi(G)$, and threshold chambers $H_1,\ldots,H_m$.
For $1\le i\le m$, let $c_i=c(H_i)$.
Since each $H_i$ is matchable, by Lemma~\ref{lem:peel}, we have $c_i\ge0$.

By  Lemmas~\ref{lem:product} and~\ref{lem:cross}, we have $\Phi(F)=\prod_i\Phi(H_i)$ and $\sum_i c_i\ge c(F)\ge c(G)$.
Lemma~\ref{lem:threshold} bounds each $\Phi(H_i)$ by $L(c_i)$ from below.
Applying Proposition~\ref{prop:submult} and using the monotonicity of $L$, we obtain
\begin{equation}\label{eq:matching-lower}
 \Phi(G)\ge\Phi(F)=\prod_{i=1}^m\Phi(H_i)\ge\prod_{i=1}^m L(c_i)
 \ge L\!\left(\sum_{i=1}^m c_i\right)\ge L(c(G)).
\end{equation}
This completes the proof of Theorem \ref{thm:upper}.
\end{proof}

In the end of this section, we give the proofs of Corollaries \ref{cor:upper} and \ref{cor:envelope}.

\begin{proof}[Proof of Corollary~\ref{cor:upper}]
Let $t,k$ be as in Conjecture~\ref{conj:upper}.
By \eqref{eq:L}, $L(C_p)=kD_t$ and $L(C_p+1)=(k+1)D_t$, where for $k=2t$ we use
$D_{t+1}=(2t+1)D_t$.
Since $kD_t\le p<(k+1)D_t$, we obtain $L(C_p)\le p<L(C_p+1)$.
By the strict increase of $L$, we have
\begin{equation}\label{eq:inverse}
 C_p=\max\{c\in\mathbb Z_{\ge0}:L(c)\le p\}.
\end{equation}
Let $G$ contain exactly $p$ perfect matchings.
If $c(G)<0$, then the result holds clearly since $C_p\ge0$.
So we assume that $c(G)\ge0$.
Then  by Theorem~\ref{thm:upper}, we have $L(c(G))\le p$, so \eqref{eq:inverse} yields $c(G)\le C_p$.
Applying \eqref{eq:attainment}, we have $c_p\le C_p$.
Taking $G$ to be $p$-extremal of order $n$ gives $f(n,p)\le n^2/4+C_p$.
\end{proof}

\begin{proof}[Proof of Corollary~\ref{cor:envelope}]
Let $t\ge1$ and $1\le k\le2t$ be integers, and let $q=kD_t$.
By the definition of $C_q$ in Conjecture~\ref{conj:upper}, we have $C_q=t(t-1)+k-1$. Corollary~\ref{cor:upper} implies that  $f(n,q)\le n^2/4+C_q$ for every admissible order.
By Remark, a graph with exactly $q$ perfect matchings attains excess $C_q$ on $2t$ vertices when $k=1$ and on $2t+2$ vertices when $k\ge2$.
Since each Hetyei extension retains the matching count and the excess by \eqref{eq:extension}, we have $f(n,q)=n^2/4+C_q$ at every larger even order as well.

To prove the formula for the  maximum, let $p\ge1$ and choose $t,k$ so that $kD_t\le p<(k+1)D_t$ and $1\le k\le2t$.
By \eqref{eq:inverse}, $C_q\le C_p$ whenever $q\le p$.
Hence by Corollary~\ref{cor:upper}, we have $c_q\le C_p$ for every such $q$.
For $q=kD_t$, note that $q\le p$ and $C_q=C_p$.
The graph in Remark has exactly $q$ perfect matchings and excess $C_q$.
So by \eqref{eq:attainment}, we have $c_q\ge C_q=C_p$, which proves $\max_{1\le q\le p}c_q=C_p$.
\end{proof}

\section{Proof of Theorem~\ref{thm:lower}}\label{sec:lower}

We prove Theorem~\ref{thm:lower} by modifying a graph obtained by repeated Hetyei extension.
For a fixed number of perfect matchings  $p\ge2$, let $t=\lfloor\log_3(4p-3)\rfloor$.
We first obtain the weight of each vertex of the Hetyei graph on $2t$ vertices by Lemma~\ref{lem:weights}.
Then Lemma~\ref{lem:selection} gives a selection $S$ of vertices of total weight $p-1$ with $|S|\ge\lfloor(t+2)/3\rfloor$.
Proposition~\ref{prop:realization} finally gives a graph with exactly $p$ perfect matchings and excess $|S|$.

We now describe the underlying Hetyei graph.
For $t\ge1$, let the graph $H_t$ have vertex sets
$L_t=\{\ell_1,\ldots,\ell_t\}$ and $R_t=\{r_1,\ldots,r_t\}$,
where $L_t$ induces a clique, $R_t$ is independent, and
$\ell_i r_j\in E(H_t)$ if and only if $i\le j$. Then
\[
 e(H_t)=\binom{t}{2}+\frac{t(t+1)}2=t^2,
\]
and $\Phi(H_t)=1$ since $r_1$ must be matched to $\ell_1$, and then
induction forces all edges $\ell_i r_i$.
For $v\in V(H_t)$,  let
\begin{equation}\label{eq:weight}
 \tau_t(v):=\sum_{w\in V(H_t)\setminus\{v\}}\Phi(H_t-\{v,w\}).
\end{equation}
Thus $\tau_t(v)$ is the number of near-perfect matchings of the graph
$H_t-\{v\}$, since the summand indexed by $w$ in
\eqref{eq:weight} counts precisely the matchings that leave $w$ uncovered.

\begin{lemma}\label{lem:weights}
For $1\le i\le t$, $\tau_t(\ell_i)=2^{i-1}$ and
$\tau_t(r_i)=2^{i-1}3^{t-i}$.
\end{lemma}

\begin{proof}
We prove both formulas by induction on $t$.
For $t=1$, we have $\tau_1(\ell_1)=\tau_1(r_1)=1$ by \eqref{eq:weight}.
Let $t\ge2$.
By the definition of $H_t$, we can obtain $H_t$ from a copy of $H_{t-1}$, on indices $2,\ldots,t$, by adding a universal vertex $\ell_1$ and a vertex $r_1$ adjacent only to $\ell_1$.
For $v$ in the copy of $H_{t-1}$, let $\tau_{t-1}(v)$ denote the weight of $v$ in the copy.

We first estimate the weights of $\ell_1$ and $r_1$.
Note that deleting $\ell_1$ isolates $r_1$.
So every near-perfect matching of $H_t-\{\ell_1\}$ leaves $r_1$ uncovered and consists
of the unique perfect matching of $H_{t-1}$.
Hence $\tau_t(\ell_1)=1$.
In the graph $H_t-\{r_1\}$, exactly one near-perfect matching leaves $\ell_1$ uncovered, since $H_{t-1}$ has a unique perfect matching.
If the uncovered vertex is $v\in V(H_{t-1})$, then $\ell_1$ is matched to some $w\in V(H_{t-1})\setminus\{v\}$.
For each such $w$, deleting $\ell_1w$ gives a bijection with the perfect matchings of $H_{t-1}-\{v,w\}$.
Thus, by \eqref{eq:weight}, we have
\[
 \tau_t(r_1)=1+\sum_{v\in V(H_{t-1})}\tau_{t-1}(v).
\]
By the induction hypothesis, we have
\[
 \sum_{v\in V(H_{t-1})}\tau_{t-1}(v)
 =\sum_{i=0}^{t-2}2^i+\sum_{i=0}^{t-2}2^i3^{t-2-i}
 =(2^{t-1}-1)+(3^{t-1}-2^{t-1})=3^{t-1}-1.
\]
Thus $\tau_t(r_1)=3^{t-1}$.

To estimate the remaining weights, let $v\in V(H_{t-1})$.
We show that
\begin{equation}\label{eq:weight-doubling}
 \tau_t(v)=2\tau_{t-1}(v).
\end{equation}
Let $M$ be a near-perfect matching of $H_{t-1}-\{v\}$ with uncovered vertex $w$.
Adding either $\ell_1r_1$ or $\ell_1w$ to $M$, we obtain a near-perfect matching of $H_t-\{v\}$.
Conversely, let $M'$ be a near-perfect matching of $H_t-\{v\}$.
If $M'$ covers $r_1$, then $M'$ contains $\ell_1r_1$.
If $M'$ leaves $r_1$ uncovered, then $M'$ matches $\ell_1$ to a vertex $w$ of $H_{t-1}-\{v\}$.
In both cases, deleting the edge of $M'$ at $\ell_1$ recovers $M$.
Thus each $M$ has exactly two extensions, which proves \eqref{eq:weight-doubling}.

Since index $i$ in $H_t$ corresponds to index $i-1$ in $H_{t-1}$, the induction hypothesis now gives, for $2\le i\le t$, $\tau_t(\ell_i)=2\cdot2^{i-2}=2^{i-1}$, and $\tau_t(r_i)=2\cdot2^{i-2}3^{(t-1)-(i-1)}=2^{i-1}3^{t-i}$.
This completes the proof of Lemma \ref{lem:weights}.
\end{proof}

Regard equal numerical weights at different vertices as distinct,
labeled entries.
By Lemma~\ref{lem:weights}, the multiset of all
vertex weights is
\begin{equation}\label{eq:multiset}
 W_t:=\{2^i:0\le i<t\}\uplus\{2^i3^{t-1-i}:0\le i<t\},
\end{equation}
where $\uplus$ denotes multiset union.
The vertices $\ell_1,r_1$ contribute $1,3^{t-1}$, respectively.
By \eqref{eq:weight-doubling}, the remaining vertices contribute
twice their weights in $H_{t-1}$. Thus
\begin{equation}\label{eq:wmult-rec}
 W_t=\{1,3^{t-1}\}\uplus2W_{t-1}\qquad(t\ge2).
\end{equation}
A selection uses each labeled entry at most once.

\begin{lemma}\label{lem:selection}
Let $t\ge1$ and let $q$ be an integer such that
$(3^t-1)/4\le q\le(3^{t+1}+1)/4$. Then $q$ is the sum of a
selection from $W_t$ containing at least $\lfloor(t+2)/3\rfloor$
entries.
\end{lemma}

\begin{proof}

For $1\le j\le t$, let

\begin{align}\label{eq:selection-interval}
 I_j:=\left[\frac{3^j-1}{4},\,\frac{3^{j+1}+1}{4}\right].
\end{align}
Note that $I_1\cap\mathbb Z=\{1,2\}$. Since $W_1=\{1,1\}$,
each $q_1\in I_1\cap\mathbb Z$ is the sum of $q_1$ labeled entries of $W_1$.

For $j\ge2$ and any integer $q_j\in I_j$, let $s=3^{j-1}$. We show
that there are digits $a_j,b_j\in\{0,1\}$ and an integer $q_{j-1}\in I_{j-1}$
such that
\begin{align}\label{eq:digits}
 q_j=a_j+b_js+2q_{j-1}.
\end{align}
The digits $a_j,b_j$ indicate whether the two new entries $1,s$ in
\eqref{eq:wmult-rec} are selected.

Let $b_j=0$ if $q_j\le(3s+1)/2$ and let $b_j=1$ otherwise.
Let $q_{j-1}=\lfloor(q_j-b_js)/2\rfloor$ and let $a_j=q_j-b_js-2q_{j-1}$.
Then $a_j\in\{0,1\}$ and \eqref{eq:digits} holds. To prove that
$q_{j-1}\in I_{j-1}$, note that
$I_{j-1}=[(s-1)/4,(3s+1)/4]$ by \eqref{eq:selection-interval}. If $b_j=0$, then
$(3s-1)/4\le q_j\le(3s+1)/2$. Since $s\ge3$, we have
\[
\frac{s-1}4\le\frac{3s-5}8
 \le\frac{q_j-1}{2}\le q_{j-1}\le\frac{q_j}{2}
 \le\frac{3s+1}4.
\]
If $b_j=1$, then $q_j\ge(3s+3)/2$ since $(3s+1)/2$ is an
integer. Also, by \eqref{eq:selection-interval}, we have $q_j\le(9s+1)/4$. Thus
\[
\frac{s-1}4\le\frac{s+1}4\le\frac{q_j-s-1}{2}
 \le q_{j-1}\le\frac{q_j-s}{2}
 \le\frac{5s+1}8\le\frac{3s+1}4.
\]
Hence $q_{j-1}\in I_{j-1}$ in both cases.

Starting with $q_t=q$, apply \eqref{eq:digits} successively down to
$q_1$. Let $A_1$ consist of $q_1$ labeled entries of $W_1$. For
$2\le j\le t$, let $A_j$ consist of the doubled entries of $A_{j-1}$,
together with the new entry $1$ if $a_j=1$ and the new entry $3^{j-1}$
if $b_j=1$. By \eqref{eq:wmult-rec}, all selected labels are distinct.
By \eqref{eq:digits}, $A_j$ has total weight $q_j$ whenever $A_{j-1}$
has total weight $q_{j-1}$. Thus $A_t$ has total weight $q$, and
\begin{equation}\label{eq:selection-count}
 |A_t|=q_1+\sum_{j=2}^t(a_j+b_j).
\end{equation}

\begin{claim}\label{cl:nonzero-triple}
Among any three consecutive indices in $\{2,\ldots,t\}$, at least one
index $i$ satisfies $a_i+b_i\ge1$.
\end{claim}

\begin{proof}[Proof of Claim~\ref{cl:nonzero-triple}]
By contradiction. Suppose that $a_i+b_i=0$ for $i=j-2,j-1,j$, where $4\le j\le t$.
Then by \eqref{eq:digits}, we have $q_i=2q_{i-1}$ for all three indices, so
$q_j=8q_{j-3}$. Since $q_j\in I_j$ and $q_{j-3}\in I_{j-3}$,
by \eqref{eq:selection-interval}, we have
\[
 \frac{3^j-1}{4}\le q_j=8q_{j-3}\le8\,\frac{3^{j-2}+1}{4}.
\]
Thus $3^j-8\cdot3^{j-2}\le9$, which implies that $3^{j-2}\le9$
and hence $j=4$. By \eqref{eq:selection-interval}, $q_4\ge20$
and $q_1\le2$. So $20\le q_4=8q_1\le16$, a contradiction.
Hence the claim holds.
\end{proof}

Group the indices $2,\ldots,t$ into $\lfloor(t-1)/3\rfloor$
disjoint consecutive triples and at most two remaining indices.
By Claim~\ref{cl:nonzero-triple}, each triple contributes at least one
to the sum in \eqref{eq:selection-count}. Since $q_1\ge1$, we obtain
$|A_t|\ge1+\lfloor(t-1)/3\rfloor=\lfloor(t+2)/3\rfloor$.

The proof of Lemma \ref{lem:selection} is complete.
\end{proof}

For $S\subseteq V(H_t)$, let $G_t(S)$ be the graph obtained from $H_t$ by adding two vertices $x,y$,
joining $x$ to every vertex of $H_t$ and to $y$, and joining $y$
to every vertex of $S$.

\begin{proposition}\label{prop:realization}
The graph $G_t(S)$ has order $2t+2$ and satisfies $c(G_t(S))=|S|$, and $\Phi(G_t(S))=1+\sum_{v\in S}\tau_t(v)$.
\end{proposition}

\begin{proof}
By the definitions of $H_t$ and $G_t(S)$, $n(G_t(S))=2t+2$ and $e(G_t(S))=e(H_t)+2t+1+|S|=(t+1)^2+|S|$.
Thus by the definition of excess, we have $c(G_t(S))=|S|$.

Since $H_t$ has a unique perfect matching, there is exactly one perfect
matching containing $xy$. Every other perfect matching contains $yv$
for a uniquely determined $v\in S$ and $xw$ for a uniquely determined
$w\in V(H_t)\setminus\{v\}$. The remaining edges form an arbitrary
perfect matching of $H_t-\{v,w\}$.
Conversely, adjoining $yv$ and $xw$ to any perfect matching of $H_t-\{v,w\}$, we may get a perfect matching of $G_t(S)$.
Thus, for each $v\in S$, the sum in \eqref{eq:weight} counts exactly the perfect matchings containing $yv$. Summing over $v\in S$ and adding the matching containing $xy$ proves $\Phi(G_t(S))=1+\sum_{v\in S}\tau_t(v)$.
\end{proof}

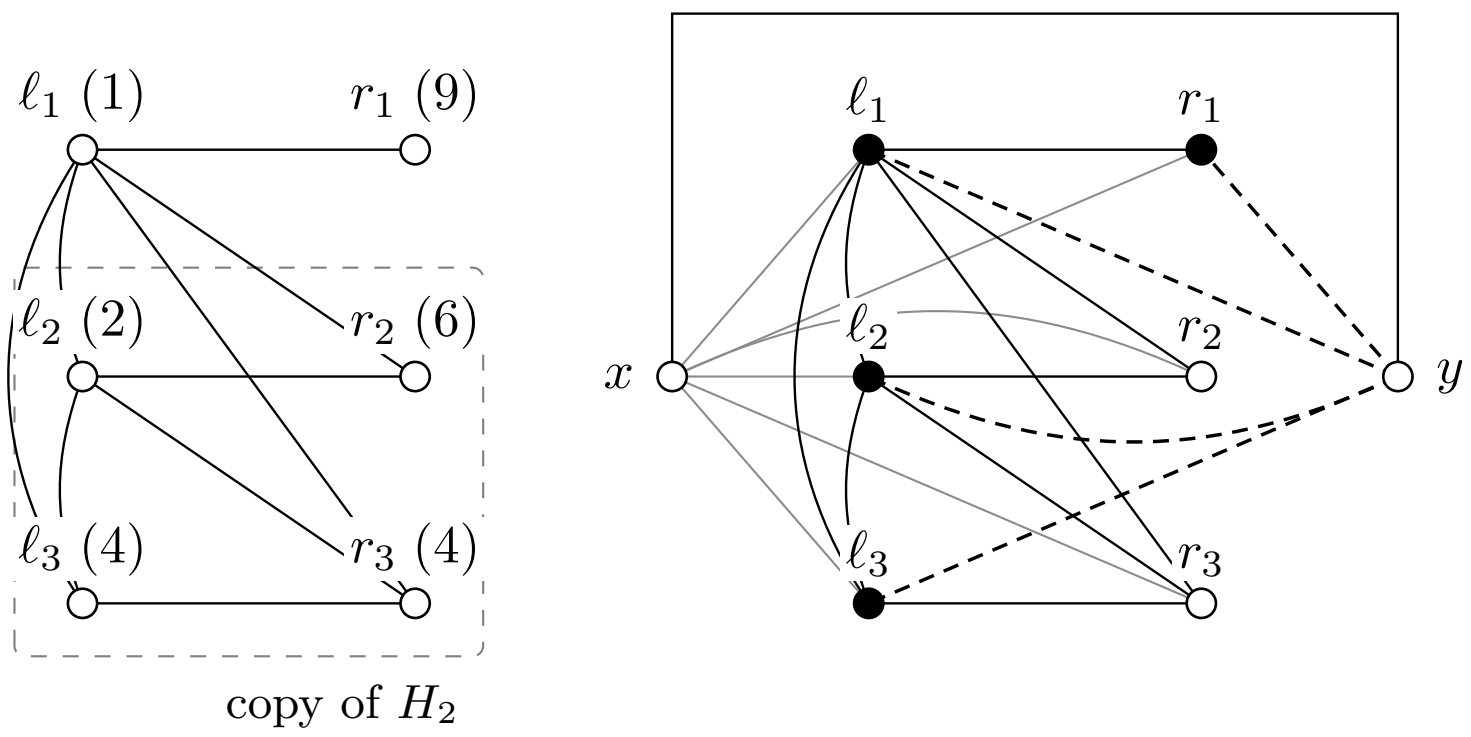
\begin{figure}[!htbp]
\centering
\begin{tikzpicture}[
    x=1cm,y=1cm,
    core edge/.style={line width=.45pt},
    extra edge/.style={draw=black!45,line width=.4pt},
    selected edge/.style={line width=.65pt,dash pattern=on 3pt off 2pt},
    vertex/.style={circle,draw=black,fill=white,line width=.5pt,
      inner sep=0pt,outer sep=0pt,minimum size=5.5pt},
    vertex label/.style={anchor=south,fill=white,inner sep=1pt,
      outer sep=0pt,font=\small,yshift=4.2pt}]
  \foreach \panel/\offset in {a/0,b/5.2} {
    \begin{scope}[xshift=\offset cm]
      \foreach \i/\row in {1/1.5,2/0,3/-1.5} {
        \coordinate (\panel-l\i) at (0,\row);
        \coordinate (\panel-r\i) at (2.2,\row);
      }
    \end{scope}
  }

  \draw[gray,dashed,rounded corners=2pt,line width=.4pt]
    (-.45,-1.85) rectangle (2.65,.72);
  \node[anchor=north east,inner sep=0pt,font=\footnotesize]
    at (2.5,-2.03) {copy of $H_2$};

  \begin{scope}[xshift=5.2cm]
    \coordinate (x) at (-1.3,0);
    \coordinate (y) at (3.5,0);
    \foreach \v in {l1,l2,l3,r1,r3}
      \draw[extra edge] (x)--(b-\v);
    \draw[extra edge] (x) .. controls + (25:1.365) and + (155:1.365) .. (b-r2);
    \draw[core edge] (x)--(-1.3,2.4)--(3.5,2.4)--(y);
  \end{scope}

  \foreach \panel in {a,b} {
    \foreach \i/\j in {1/2,2/3}
      \draw[core edge] (\panel-l\i)
        .. controls + (250:.585) and + (110:.585) .. (\panel-l\j);
    \draw[core edge] (\panel-l1)
      .. controls + (236:1.17) and + (124:1.17) .. (\panel-l3);
    \foreach \i/\j in {1/1,1/2,1/3,2/2,2/3,3/3}
      \draw[core edge] (\panel-l\i)--(\panel-r\j);
  }
  \foreach \v in {l1,l3,r1}
    \draw[selected edge] (y)--(b-\v);
  \draw[selected edge] (y)
    .. controls + (205:1.365) and + (335:1.365) .. (b-l2);

  \foreach \i/\leftweight/\rightweight in {1/1/9,2/2/6,3/4/4} {
    \node[vertex] at (a-l\i) {};
    \node[vertex] at (a-r\i) {};
    \node[vertex label] at (a-l\i) {$\ell_{\i}\;(\leftweight)$};
    \node[vertex label] at (a-r\i) {$r_{\i}\;(\rightweight)$};
    \node[vertex label] at (b-l\i) {$\ell_{\i}$};
    \node[vertex label] at (b-r\i) {$r_{\i}$};
  }
  \foreach \v in {l1,l2,l3,r1}
    \node[vertex,fill=black] at (b-\v) {};
  \foreach \v in {r2,r3}
    \node[vertex] at (b-\v) {};
  \node[vertex] at (x) {};
  \node[vertex] at (y) {};
  \node[left=6pt,inner sep=1pt,font=\small] at (x) {$x$};
  \node[right=6pt,inner sep=1pt,font=\small] at (y) {$y$};

  \node[inner sep=0pt,font=\small] at (1.1,-2.56)
    {(a) $H_3$ and its vertex weights};
  \node[inner sep=0pt,font=\small] at (6.3,-2.56)
    {(b) $G_3(S)$, with $S$ filled};
\end{tikzpicture}
\caption{An illustration of Lemmas~\ref{lem:weights} and~\ref{lem:selection}.}
\label{fig:lower}
\end{figure}

Figure~\ref{fig:lower} illustrates the construction for $p=17$.
Then $t=\lfloor\log_3(4p-3)\rfloor=3$ and $q_3=p-1=16$.
The recursion in the proof of Lemma~\ref{lem:selection} takes $(a_3,b_3)=(1,1)$ and $(a_2,b_2)=(1,0)$, leaving $q_1=1$.
Choosing the clique-side vertex at the terminal step, we have
\[
 16=1+9+2(1+2\cdot1)
 =\tau_3(\ell_1)+\tau_3(r_1)+\tau_3(\ell_2)+\tau_3(\ell_3).
\]
Let $S=\{\ell_1,r_1,\ell_2,\ell_3\}$.
Then $S$ has total weight $16$.
By Proposition~\ref{prop:realization}, $G_3(S)$ has eight vertices.
Since $|S|=4$, by Proposition~\ref{prop:realization} again, we have $\Phi(G_3(S))=1+16=17$
and $c(G_3(S))=4$.
So $G_3(S)$ has $4^2+4=20$ edges.

\begin{proof}[Proof of Theorem~\ref{thm:lower}]
Let $p\ge2$ be an integer,  $q=p-1$, and $t=\lfloor\log_3(4p-3)\rfloor$.
Since $3^t\le4p-3<3^{t+1}$, we have $t\ge1$ and
\[
 \frac{3^t-1}{4}\le q<\frac{3^{t+1}-1}{4}<\frac{3^{t+1}+1}{4}.
\]
Thus $q\in I_t$ by \eqref{eq:selection-interval}.
By Lemmas~\ref{lem:weights} and~\ref{lem:selection}, there is a subset $S$ of $V(H_t)$ such that $\sum_{v\in S}\tau_t(v)=p-1$ and $|S|\ge\lfloor(t+2)/3\rfloor=\lceil t/3\rceil$.

Let $G_p=G_t(S)$.
By Proposition~\ref{prop:realization}, one can see that $ n(G_p)=2t+2$, $\Phi(G_p)=p,$
\begin{equation}\label{eq:constructed-graph}
c(G_p)=|S|\ge\lceil t/3\rceil.
\end{equation}
Note that $3^{t+1}>4p-3>3(p-1)$. So $3^t>p-1$, which implies $3^t\ge p$ since $3^t$ and $p$ are integers.
Hence $t\ge\log_3 p$.
By \eqref{eq:attainment} and \eqref{eq:constructed-graph}, we have
\begin{equation}\label{eq:pointwise-excess}
 c_p\ge c(G_p)\ge \lceil t/3\rceil\ge\tfrac13\log_3 p .
\end{equation}
For every integer $r\ge p$, \eqref{eq:pointwise-excess} applied with $r$ in place of $p$ gives $c_r\ge\frac13\log_3 r\ge\frac13\log_3 p$.
Taking the minimum over $r\ge p$, we obtain that $m_p\ge(\log_3 p)/3$.
This completes the proof of Theorem \ref{thm:lower}.
\end{proof}

\begin{proof}[Proof of Corollary~\ref{cor:sublinear}]

Let $p\ge2$ and let $n$ be admissible for $p$.
Let $t,k$ be as in Conjecture~\ref{conj:upper}.
Since $3^{t-1}\le D_t\le p$, we have $t\le1+\log_3 p$.
Thus by Corollary~\ref{cor:upper} and $k\le2t$, we have
\begin{equation}\label{eq:sublinear-upper}
 f(n,p)-n^2/4\le C_p\le t(t+1)-1=O((\ln p)^2).
\end{equation}

For the lower bound, let $G_p$ be the graph such that  $n(G_p)=2t+2$, $\Phi(G_p)=p,$
and $c(G_p)=|S|\ge\lceil t/3\rceil$,  and let $N=n(G_p)=2\lfloor\log_3(4p-3)\rfloor+2$.
If $n\ge N$, applying \((n-n(G_p))/2\) successive Hetyei extensions yields a graph of order \(n\) with exactly \(p\) perfect matchings and excess \(c(G_p)\ge 0\) by \eqref{eq:extension}.
Thus $f(n,p)-n^2/4\ge c(G_p)\ge0$.
If $n<N$, then $f(n,p)\ge0$ gives $f(n,p)-n^2/4\ge-N^2/4$.
Since $N=O(\ln p)$, by the two cases and \eqref{eq:sublinear-upper}, we obtain that $|f(n,p)-n^2/4|=O((\ln p)^2)=o(p)$ uniformly over admissible $n$.
\end{proof}

\end{document}